\documentclass[12pt,twoside]{article}

\usepackage{amsmath, graphicx, amsfonts,amssymb}
\usepackage{amsfonts,mathrsfs, color, amsthm}
\usepackage{ url, booktabs}

\usepackage{bm}
\usepackage{dsfont}
\usepackage{enumitem}
\usepackage{subcaption}
\usepackage{fancyhdr}
\newenvironment{italictext}
{\par\itshape}
{\par}

\usepackage{cite}

\usepackage[colorlinks=true]{hyperref}
\hypersetup{
    linkcolor=blue,          
    citecolor=red,        
    filecolor=blue,      
    urlcolor=cyan
}

\numberwithin{equation}{section}

\newcommand{\be}{\begin{eqnarray}}
\newcommand{\ee}{\end{eqnarray}}
\newcommand{\ce}{\begin{eqnarray*}}
\newcommand{\de}{\end{eqnarray*}}
\newtheorem{theorem}{Theorem}[section]
\newtheorem{lemma}[theorem]{Lemma}
\newtheorem{remark}[theorem]{Remark}
\newtheorem{definition}[theorem]{Definition}
\newtheorem{proposition}[theorem]{Proposition}

\newtheorem{Examples}[theorem]{Example}
\newtheorem{corollary}[theorem]{Corollary}

\newenvironment{proof of theorem 1.2}{{\it Proof of Theorem 1.2}.}{{\hfill 	
$\square$\hskip - \parfillskip}}
\newenvironment{proof of theorem 3.1}{{\it Proof of Theorem \ref{t3.6}}.}{{\hfill 	
		$\square$\hskip - \parfillskip}}
\newenvironment{proof of theorem 1.1}{{\it Proof of Theorem \ref{t1.1}}.}{{\hfill 	
		$\square$\hskip - \parfillskip}}
\newenvironment{proof of theorem 1.4}{{\it Proof of Theorem \ref{t1.4}}.}{{\hfill 	
		$\square$\hskip - \parfillskip}}
\newenvironment{proof of theorem 1.6}{{\it Proof of Theorem 1.6}.}{{\hfill 	
		$\square$\hskip - \parfillskip}}
\newenvironment{proof of theorem 5.3}{{\it Proof of Theorem 5.3}.}{{\hfill 	
		$\square$\hskip - \parfillskip}}
\newenvironment{proof of (1.3)}{{\it Proof of (1.3)}.}{{\hfill 	
		$\square$\hskip - \parfillskip}}
\newenvironment{proof of theorem 1.8}{{\it Proof of Theorem 1.8}.}{{\hfill 	
			$\square$\hskip - \parfillskip}}
\newenvironment{proof of corollary 1.6 and 1.7}{{\it Proof of Corollary 1.6 and 1.7}.}{{\hfill 	
		$\square$\hskip - \parfillskip}}

\makeatletter

\newcommand{\Rmnum}[1]{\expandafter\@slowromancap\romannumeral #1@}
\makeatother

\def\pa{\partial}

\def\th{\theta}

\def\p{\partial}

\def\[{{\Big[}}
\def\]{{\Big]}}
\def\<{{\langle}}
\def\>{{\rangle}}
\def\({{\Big(}}
\def\){{\Big)}}

\def\bx{{\mathbf{x}}}

\def\min{{\mathord{{\rm min}}}}

\def\={&\!\!=\!\!&}

\def\1{{\mathbf{1}}}

\def\geq{\geqslant}
\def\leq{\leqslant}
\def\ge{\geqslant}
\def\le{\leqslant}

\def\k{\kappa}

\def\th{\theta}

\def\p{\partial}

\def\[{{\Big[}}
\def\]{{\Big]}}
\def\<{{\langle}}
\def\>{{\rangle}}
\def\({{\Big(}}
\def\){{\Big)}}

\def\bx{{\mathbf{x}}}

\def\min{{\mathord{{\rm min}}}}

\def\={&\!\!=\!\!&}
\def\bt{\begin{theorem}}
\def\et{\end{theorem}}
\def\bl{\begin{lemma}}
\def\el{\end{lemma}}
\def\br{\begin{remark}}
\def\er{\end{remark}}
\def\bx{\begin{Examples}}
\def\ex{\end{Examples}}
\def\bd{\begin{definition}}
\def\ed{\end{definition}}
\def\bp{\begin{proposition}}
\def\ep{\end{proposition}}
\def\bc{\begin{corollary}}
\def\ec{\end{corollary}}
\def\A{\tilde{A}}

\def\R{\mathbb{R}}
\def\S{\mathbb{S}}
\def\={&\!\!=\!\!&}
\def\al{\alpha}
\def\be{\beta}

\def\pa{\partial}

\def\th{\theta}
\def\ep{\epsilon}

\def\C{\mathcal{C}}
\def\CC{\mathcal{C_{\theta}}}
\def\th{\cot\theta}
\def\k{\mathcal{K}}
\def\h{\mathcal{H}^{n}}
\def\whs{\widehat{\Sigma}}

 \def\R{\mathbb R}
 \def\R{\mathbb R}

\def\<{\langle} \def\>{\rangle}

\def\bpf{\begin{proof}}
\def\epf{\end{proof}}

\allowdisplaybreaks

\begin{document}

\title{Non-even capillary $L^{p}$ Minkowski problem for $1<p<n+1$}
\author{Shanwei Ding, Guanghan Li, and Mengliang Liu\thanks{Corresponding author.}}

\date{}

\maketitle

\begin{abstract}
This paper addresses the non-even capillary $L^p$ Minkowski problem for $1<p<n+1$, which has remained open. By employing a volume-preserving Gauss curvature flow and an approximation argument, we establish the existence of solutions to the capillary $L^{p}$ Minkowski problem for $1<p<n+1$ without assuming the prescribed measure to be even, and therefore obtain a weak solution to a Monge-Amp\`ere type equation with a Robin boundary condition. Moreover, we provide an alternative approach for solving this even capillary $L^p$ Minkowski problem.

	\vskip 2mm \noindent {\bf 2020 Mathematics Subject Classification:}  53C21, 35K55, 52A20.

	\vskip 1mm \noindent {\bf Keywords:} Curvature flow, Capillary $L^{p}$-Minkowski problem, Capillary hypersurface, Non-even solution.
\end{abstract}

\setcounter{tocdepth}{2}

	\section{Introduction}
The classical Minkowski problem asks for a convex body whose surface area measure equals a prescribed spherical Borel measure. This problem has been completely resolved; the necessary and sufficient condition was established through the seminal contributions of Minkowski \cite{Min97,Min03}, Alexandrov \cite{A1}, Lewy \cite{L1}, Nirenberg \cite{N1}, Pogorelov \cite{P1}, Cheng-Yau \cite{Yau1}, and many other mathematicians.

As a nontrivial generalization, the $L^p$ surface area measure arises from the first variation of the volume with respect to Firey's $p$-sums. Let $\mathcal{K}_{0}$ denote the set of convex bodies in $\mathbb{R}^{n+1}$ containing the origin in their interior. For a convex body $K\in\mathcal{K}_{0}$, the $L^p$-surface area measure $d S_{p}$ on $\mathbb{S}^n$ is defined by
	\begin{eqnarray}\label{Lp-surface-area-mea}
		dS_{p}=h^{1-p} dS,
	\end{eqnarray}where $h$ is the support function of $K$, and $d S$ is the standard surface area measure of $K$. Accordingly, Lutwak \cite{Lut1} introduced the $L^{p}$ Minkowski problem, which asks for a convex body with prescribed $L^{p}$ surface area measure:

\begin{italictext}
Given a finite, nontrivial Borel measure $\omega$ on $\mathbb{S}^{n}$, does there exist a convex body $K\in \mathcal{K}_{0}$ such that its $L^p$ surface area measure $dS_{p}$ coincides with $\omega$?
\end{italictext}

Using variational methods, Lutwak \cite{Lut1} solved the case $p>1$ when the prescribed measure is even. Subsequently, Lutwak and Oliker \cite{Lut2} established existence results in the even, regular case for $p>1$.	
Building on Lutwak's foundational work, the $L^p$ Minkowski problem has been extensively investigated across various ranges of $p$. Foundational results were established in \cite{Chen-anisotropic-Lp, Chou-Wang, Guan-Lin-preprint, Zhu, Chen-Li-Zhu-2017, Zhu-2017,c-k-l}, and further developments can be found in \cite{Li-Xu, Ding-Li-arxiv-2024, GLW24} and the references therein.
	
Motivated by the classical Minkowski problem and its $L^p$ extension, analogous questions naturally arise for capillary hypersurfaces. We now recall the relevant geometric setup.
	Let $\{E_i\}_{i=1}^{n+1}$ be the standard orthonormal basis of $\R^{n+1}$, $\R^{n+1}_{+}=\{x\in\R^{n+1}| \<x,E_{n+1}\>>0\}$ be the upper Euclidean half-space, $\Sigma\subset\overline{\R^{n+1}_{+}}$ be a properly embedded, smooth compact hypersurface with boundary such that
	$$\rm{int}(\Sigma)\subset\R^{n+1}_{+}\qquad \mathrm{and} \qquad\partial\Sigma\subset\partial\R^{n+1}_{+}.$$
	We call $\Sigma\subset\overline{\R^{n+1}_{+}}$ a {\emph{capillary hypersurface}} if $\Sigma$ intersects $\partial\R^{n+1}_{+}$ at a constant contact angle $\theta\in (0,\pi)$. Let $\nu$ be the unit outward normal, i.e., the Gauss map of $\Sigma$ with respect to the domain $\widehat{\Sigma}$, where $\widehat{\Sigma}$ is a bounded closed region in $\overline{\R^{n+1}_{+}}$ enclosed by the capillary hypersurface $\Sigma$ and $\partial\R^{n+1}_{+}$. The contact angle $\theta$ is defined by
	$$\cos(\pi-\theta) = \langle \nu , e\rangle,\ \mathrm{ on }\ \Sigma\cap \partial\R^{n+1}_{+},$$
	where $e:= -E_{n+1}$ is the unit outward normal of $\partial\R^{n+1}_{+}$. If $\Sigma$ is convex, the enclosed domain $\widehat \Sigma$ is a convex body in $\mathbb R^{n+1}$. In this case, the Gauss image $\nu(\Sigma)$ of $\Sigma$ lies in the spherical cap
	$$\S^n_{\theta}:=\left\{x\in \S^{n } | \langle x, E_{n+1}\rangle \geq \cos\theta\right\}.$$
	Instead of the usual Gauss map $\nu$, it is more convenient to use the following map
	$$\tilde{\nu}:= T \circ \nu: \Sigma\to \CC,$$
	where $\CC$ is the spherical cap defined by
	$$\CC:= \left\{\xi\in\overline{\R^{n+1}_{+}} |~ |\xi-\cos\theta\cdot e|=1\right\}.$$
The set $\CC$ is itself a capillary convex hypersurface. Here, $T: \S^n_{\theta}\to \CC$ denotes the vertical translation defined by $T(z)=z+\cos\theta\cdot e$. The {map} $\tilde{\nu}$ is called the {\emph{capillary Gauss map}} of $\Sigma$. {When the second fundamental form of $\Sigma$ is positive definite, $\tilde{\nu}$ is a diffeomorphism onto $\CC$, and its inverse parametrizes $\Sigma$} (see \cite[Lemma 2.2]{mz}). For convenience, we call $\widehat \Sigma$ a \emph{smooth $\theta$-capillary convex body}, if $\Sigma$ is a $\theta$-capillary convex hypersurface in $\overline{\R^{n+1}_{+}}$.
Denote by $\mathcal{K}_{\theta}$ the set of all smooth capillary convex bodies in $\overline{\mathbb{R}^{n+1}_{+}}$ with contact angle $\theta$, and by $\mathcal{K}^{\circ}_{\theta}$ the subset of $\mathcal{K}_{\theta}$ consisting of those bodies whose flat boundary part contains the origin of $\R^{n+1}$ as an interior point.
	
The capillary area measure (see for instance \cite{M-W-W}) of $\Sigma$ is defined by
	$$m_{\theta}(B):= \int_{\tilde{\nu}^{-1}(B)} \big(1 + \cos \theta\,  \langle \nu, e\rangle\big) \, d \mathcal{H}^{n}(x)$$
	for all Borel sets $B \subset \mathcal{C}_\theta$, where $d\mathcal{H}^{n}(x)$ denotes the $n$-dimensional Hausdorff measure. {When the second fundamental form of $\Sigma$ is positive definite, the change of variables $\xi=\tilde{\nu}(x)$ gives}
	$$
	m_{\theta}(B):= \int_{B} \frac{\sin^{2}\theta + \cos \theta\,  \langle \xi, e\rangle}{\mathcal{K}(\tilde{\nu}^{-1}(\xi))} \, d \mathcal{H}^{n}(\xi),
	$$
	where $\mathcal{K}$ is the Gauss curvature of $\Sigma$ and $d \mathcal{H}^{n}(\xi)$ is the area element of $\mathcal{C}_{\theta}$. We define $\ell := \sin^{2}\theta + \cos\theta\,  \langle \xi, e\rangle$ as the support function of $\mathcal{C}_\theta$, see Section \ref{sec 2} for details. For a closely related study on an anisotropic Minkowski problem for capillary hypersurfaces, we refer the reader to Ding, Gao, Li and Liu \cite{d-g-l-l}.
	
	
	The \emph{regular capillary $L^p$ Minkowski problem} \cite{M-W-W,M-W-W1} consists of solving the following Monge-Amp\`{e}re type equation with a Robin boundary condition:
	
	\begin{equation}\label{lp}
		\renewcommand{\arraystretch}{1.5}
		\left\{
		\begin{array}{rll}
			\det(\nabla^{2}h + h I) &= \psi h^{p-1}, &\quad \text{in } \mathcal{C}_\theta, \\
			\nabla_{\mu} h &= \cot\theta\, h, &\quad \text{on } \partial\mathcal{C}_\theta.
		\end{array}	
		\right.
	\end{equation}
	Here $h$ is the support function of the sought $\theta$-capillary convex body or $\theta$-capillary convex hypersurface, $\nabla h$ and $\nabla^{2}h$ denote the gradient and Hessian of $h$ with respect to a local orthonormal frame on $\CC$, $\mu$ is the outward unit normal to $\pa\CC \subset \CC$, and $\psi: \mathcal{C}_\theta \to \mathbb{R}_+$ is a smooth function. We say that $\psi: \mathcal{C}_\theta \to \mathbb{R}$ is \emph{even} if
	\begin{equation}
		\psi(-\xi_1, \ldots, -\xi_n, \xi_{n+1}) = \psi(\xi_1, \ldots, \xi_n, \xi_{n+1})\ \ \mathrm{for} \ \ \xi=(\xi_1, \ldots, \xi_n, \xi_{n+1}) \in \mathcal{C}_\theta.
	\end{equation}
	A strictly convex capillary hypersurface or capillary convex body is called even if its capillary support function is even.
	
For the regular capillary $L^p$ Minkowski problem with $\theta \in (0, \frac{\pi}{2})$, Mei, Wang and Weng solved the case $p=1$ in \cite{M-W-W}, the even case (i.e., when $\psi$ is even) for $1 < p < n+1$ and the case $p \geq n+1$ in \cite{M-W-W1}. Hu and Ivaki \cite{hu1} solved the even case for $-n-1 < p < 1$ via an iterative scheme{. Using a flow method, J.~Hu, Y.~Hu and M.~N.~Ivaki \cite{hu2} treated the even case for $p>-n-1$ and the general case for $p>n+1$}. When $1<p<n+1$, the non-even case is substantially more challenging than the even case. The essential difficulty stems from the lack of a uniform lower bound for the support function. We first introduce the concept of a non-smooth $\theta$-capillary convex body before formulating the capillary $L^p$ Minkowski problem in the weak sense; see, e.g., \cite[Appendix]{Gauss}.
\begin{definition}
\begin{enumerate}[label=(\arabic*),font=\normalfont,leftmargin=*,itemsep=4pt]
\item\rm{(Normal cone).} Let $K$ be a convex body (i.e., a compact, convex set with non-empty interior) contained in $\overline{\R^{n+1}_{+}}$. The normal cone of $K$ at the point $x\in \partial K$, denoted $\mathcal{N}_x K$, is defined by
$$
\mathcal{N}_x K:=\left\{ \zeta \in \mathbb{S}^n \mid \<\zeta,y - x\> \leq 0\ \ \mathrm{for} \ \ y \in K \right\}.
$$
\item\rm{(General capillary convex body).} Let $K$ be a convex body contained in $\overline{\mathbb{R}^{n+1}_+}$. The boundary of $K$ consists of two components: one is $K_{u}:= \partial  K\cap \R^{n+1}_{+}$, and the other, denoted by $K_{f}:= \p K\cap \partial\overline{\R^{n+1}_{+}}$, lies on $\partial \overline{\mathbb{R}^{n+1}_+}$. These two components share a common boundary, denoted by $\partial K_f$. We require that $K_u$ is nonempty and that $K_f$ contains interior points (relative to $\partial \mathbb{R}^{n+1}_+$). We refer to such a $K$ as a convex body restricted to $\overline{\mathbb{R}^{n+1}_+}$. Denote by $\mathcal{G}$ the set of all such convex bodies.
\item\label{defn-angle} \rm{($\theta$-capillary convex body).} Let $K\in \mathcal G$ and $x\in \pa K_f$, we define the contact angle $\vartheta=\vartheta (x)\in (0,\pi)$ of $K$ at the point $x \in \partial K_{f}$  by
  \begin{eqnarray*}
      \cos \vartheta= \sup\limits_{\zeta\in \mathcal N_{x}K}\<\zeta, E_{n+1}\>.
  \end{eqnarray*}
For all $x\in \p K_f$, if $\vartheta(x)\leq \theta$ for some fixed constant $\theta\in(0, \pi)$, then we call such $K$ the $\theta$-capillary convex body in $\overline{\R^{n+1}_+}$.
\end{enumerate}
  \end{definition}
Denote by $\mathcal{G}_\theta$ the set of all $\theta$-capillary convex bodies in $\overline{\mathbb{R}^{n+1}_{+}}$. Obviously, $\mathcal{K}_{\theta}\subset \mathcal{G}_\theta$. Let $K \in \mathcal{G}_{\theta}$ be a non-smooth capillary convex body. In analogy with the theory of classical convex bodies \cite{book-convex-body}, one can define the $k$-th area measure of $K$. For the justification of the definition of the $k$-th area measure of a smooth capillary convex body, we refer to \cite[Definition 2.6]{hu2b}.
\begin{definition}
Suppose $K \mathrel{{\in}} \mathcal{G}_{\theta}$. For a Borel set $\omega \subset \CC$ we define the capillary $k$-th area measure of $K$ over $\omega$ by
\begin{equation}
\widetilde{S}_{k,\theta}(K,\omega):=\int_{T^{-1}(\omega)} \ell(\zeta) d S_{k}(K,\zeta),
\end{equation}
where $S_{k}(K,\zeta)$ is the classical $k$-th area measure of the convex body $K$ and $\ell(\zeta):={\ell(T(\zeta))=}1-\cos \theta\<\zeta, E_{n+1}\>$.
\end{definition}

We now formulate the capillary $L^{p}$ Minkowski problem in the weak sense as follows:
	
\noindent	\textbf{Capillary $L^{p}$ Minkowski Problem}: Given a finite Borel measure $\sigma$ on $\CC$, we ask whether there exists $K \in \mathcal{G}_{\theta}$ {with $0\in K_f$} such that
	\begin{equation}\label{weak}
		d\widetilde{S}_{n,\theta}(K,\cdot)=\ell h_{K}^{p-1}d\sigma,
	\end{equation}
where $d\widetilde{S}_{n,\theta}(K,\cdot) $ is the capillary surface area measure of $K$.
	
If $K$ is a smooth $\theta$-capillary convex body, then $d\widetilde{S}_{n,\theta}(K,\xi)=\ell\det(\nabla^{2}h+hI)d \mathcal{H}^{n}(\xi)$, see the proof of \cite[Lemma 2.5]{hu2b}. A continuous function $0\leq h \in C(\CC)$ is called a weak solution to \eqref{lp} if it is the support function of a capillary convex body $\tilde{L} \in \mathcal{G}_{\theta}$ and $\tilde{L}$ satisfies \eqref{weak} with
	$$d\sigma=\psi d \mathcal{H}^{n}(\xi).$$
The primary goal of this paper is to solve the capillary $L^{p}$ Minkowski problem in the non-even case for $1<p<n+1$. In this regime, the solution may degenerate in the sense that the support function may vanish at certain points, meaning that the origin lies on $\partial \Sigma \subset \partial \mathbb{R}^{n+1}_+$, which creates substantial analytical difficulties. To the best of our knowledge, no existing results address the non-even case when $1<p<n+1$.	
	
	\begin{theorem}\label{thm1}
		Let $\psi \in C^{\infty}(\CC)$, $\psi>0$ and $\theta \in (0,\frac{\pi}{2})$. If $1<p<n+1$, there is a unique convex body $K \in \mathcal{G}_{\theta}$ {with $0\in K_f$} satisfying \eqref{weak} with $d\sigma=\psi d \mathcal{H}^{n}(\xi)$. In addition, $K\in \mathcal{K}_\theta$ is a smooth even capillary convex body if $\psi$ is even.
	\end{theorem}
	
Geometric flows have proved to be a powerful tool for studying Minkowski-type problems. For instance, the logarithmic Gauss curvature flow \cite{CW00} and its $L_p$ analogues \cite{BIS19,LSW20,CL21,BG25,Ding-Li-TAMS-2023} have played a central role in both the classical and $L_p$ settings. The flow \eqref{flow} introduced below can be viewed as a capillary analogue of the $L_p$ Minkowski flow with Robin boundary conditions. Recently, Mei, Wang and Weng \cite{Gauss} considered an isotropic capillary Gauss curvature flow, a capillary counterpart of Firey's variational worn stone, see e.g.,\cite{And99,brendle}. For additional capillary-related work, see \cite{hu2,hu1,hu3,hu2b,gy,Oli,yb,mcvpde}.
	
Drawing on ideas for the non-even case from \cite{Chou-Wang}, \cite{DLWY} for elliptic equations and \cite{CL21} for parabolic equations, our approach combines a suitably designed parabolic flow with an approximation argument. To carry this out, we introduce a small parameter $\ep$ and let $\phi_{\ep}$ be a smooth function in $(0, \infty)$ satisfying
	\begin{equation}\label{cut}
		\phi_{\ep}(s)=
		\renewcommand{\arraystretch}{1.5}
		\left\{
		\begin{array}{rll}
			&1\ , &\quad \text{if } s\geq2\ep, \\
			&s^{n+1-p+\ep},&\quad \text{if } 0<s\leq \ep,
		\end{array}	
		\right.
	\end{equation}
	where $\phi_{\ep}>0$ for all $s>0$. To be precise, let us also assume
	$$\frac{1}{2}s^{n+1-p+\ep}\leq \phi_{\ep}(s)\leq 1,\ \text{for}\ s\in (\ep,2\ep).$$
Let $M$ be a manifold with boundary, and let $Y_{0} : M\rightarrow \overline{\R^{n+1}_{+}}$ be an embedding of a smooth, strictly convex capillary hypersurface $M_{0}=Y_{0}(M)$. Assume that the enclosed capillary convex body $\widehat M_0$ belongs to $\mathcal K_\theta^\circ$. Given a positive function $\psi \in C^{\infty}(\CC)$, we consider a maximal smooth family on $0\leq t<T$ of smooth, strictly convex capillary hypersurfaces $M_{t}:=Y(M,t)$ satisfying	
	\begin{equation}\label{flow}
		\renewcommand{\arraystretch}{1.5}
		\left\{
		\begin{array}{rll}
			\pa_{t}Y&=\ -\frac{\psi\<Y,\nu\>^{p}\phi_{\ep}(a(t)\<Y,\nu\>)}{1+\cos\theta\<\nu,e\>}\k_{Y}{\tilde{\nu}}, &\quad \text{in } M \times [0, T), \\
			\<{\tilde{\nu}},e\>&=\ 0, &\quad \text{on } \partial M \times [0, T), \\
			Y(\cdot,0)&=\ Y_{0}(\cdot),&\quad \text{in}\ M,
		\end{array}	
		\right.
	\end{equation}
where $a(t):=\Big(\frac{V(\widehat{M}_{0})}{V(\widehat{M}_{t})}\Big)^{\frac{1}{n+1}}$. Define the rescaled embedding by
$$X(\xi,\tau(t)):=a(t)Y(\xi,t)$$
where
$$\tau(t)=\log a(t)=\frac{1}{n+1}\log\frac{V(\widehat M_0)}{V(\widehat M_t)},\qquad \tau(0)=0.$$
Set $V_T:=\lim_{t\uparrow T}V(\widehat M_t)$ and define
$$T^*:=\lim_{t\uparrow T}\tau(t)=\frac{1}{n+1}\log\frac{V(\widehat M_0)}{V_T},$$
with $T^*=\infty$ if $V_T=0$. Thus $\tau$ maps $[0,T)$ onto $[0,T^*)$. For fixed $\ep$, $T$ and $T^*$ may depend on $\ep$. In normalized time $X$ satisfies
\begin{equation}\label{reflow}
		\renewcommand{\arraystretch}{1.5}
		\left\{
		\begin{array}{rll}
			\pa_{\tau}X&=\ -\frac{(n+1)V(\widehat{M}_{0})}{\int_{\CC}\psi\phi_{\ep}(h)h^{p}d\h}\frac{\phi_{\ep}(h)\psi\<X,\nu\>^{p}}{1+\cos\theta\<\nu,e\>}\k_{X} \tilde{\nu}+X, &\quad \text{in } M \times [0,T^*), \\
			\<\tilde{\nu},e\>&=\ 0, &\quad \text{on } \partial M \times [0,T^*), \\
			X(\cdot,0)&=\ X_{0}(\cdot),&\quad \text{in}\ M.
		\end{array}	
		\right.
	\end{equation}
To derive \eqref{reflow}, we need to use \cite[Theorem 1.1 for $k=0$]{first}; the proof is straightforward. Denote $\Sigma_{\tau}:=X(M,\tau)$. Note that $\widehat{\Sigma}_{0}=\widehat{M}_{0}$ and $V(\widehat{\Sigma}_{\tau})=V(\widehat{\Sigma}_{0})$ for all $0<\tau<T^*$. We distinguish the two flows by using distinct time parameters: $t$ for the shrinking flow and $\tau$ for the volume-normalized flow.

Flow \eqref{reflow} can be reduced to the following scalar PDE of $h$,
	\begin{equation}\label{scalarflow}
		\renewcommand{\arraystretch}{1.5}
		\left\{
		\begin{array}{rll}
			\pa_{\tau}h&=\ -\al_{\ep} \psi\phi_{\ep}(h)h^{p}\k+h, &\quad \text{in } \CC \times [0,T^*), \\
			\nabla_{\mu}h&=\ \cot\theta h, &\quad \text{on } \partial \CC \times [0,T^*), \\
			h(\xi,0)&=\ h_{0}(\xi),&\quad \text{in}\ \CC,
		\end{array}	
		\right.
	\end{equation}
where $\al_{\ep}(\tau):=\frac{(n+1)V(\widehat{\Sigma}_{0})}{\eta_{\ep}(\tau)}$, and $\eta_{\ep}(\tau):=\int_{\CC}\psi\phi_{\ep}(h)h^{p}d\h$, see Section \ref{sec 2} for more details. This equation is of parabolic type since $\phi_{\ep}(s)>0$ for $s>0$. We will show that the functional
\begin{equation}
\label{mon}
	\mathcal{J}_{\ep}(\tau):=\int_{\CC}\psi \Phi_{\ep}(h(\xi,\tau))d\h
\end{equation}
is non-increasing along the flow \eqref{scalarflow}, where
\begin{equation}
\Phi_{\ep }(s):=\int_{0}^{s}\phi_{\ep}(\iota)\iota^{p-1}d\iota.
\end{equation}
Using the monotonicity of $\mathcal{J}_\ep(\tau)$ together with the volume-preserving property of the flow \eqref{reflow}, we establish uniform upper and lower bounds for $\eta_{\ep}(\tau )$ that are independent of $\ep$. We are also able to show that $\underset{\CC}{\min}\ h_{\ep} \geq \frac{1}{C_{\ep}}$ as long as the flow \eqref{reflow} exists. The $C^0$-estimate enables us to further obtain higher-order a priori estimates and to show that flow \eqref{reflow} continues to all normalized times ($T^*=\infty$), as discussed in the proof of Theorem~\ref{nonhom}. This, together with the monotonicity of $\mathcal{J}_{\varepsilon}(\tau)$, implies that there exists a sequence of times $\tau_i \to \infty$ such that $h(\cdot, \tau_i)$ converges to a positive and strictly convex function $h_{\varepsilon,\infty}$ solving the equation below
	\begin{equation}\label{converge}
		\renewcommand{\arraystretch}{1.5}
		\left\{
		\begin{array}{rll}
			\det(\nabla^{2}h + h I) &=c_{\ep}\psi \phi_{\ep}(h)h^{p-1}, &\quad \text{in } \mathcal{C}_\theta, \\
			\nabla_{\mu} h &= \cot\theta\, h, &\quad \text{on } \partial\mathcal{C}_\theta,
		\end{array}	
		\right.
	\end{equation}
where $c_{\ep}>0$ is a constant. We then show that there exists a sequence $\ep_i \rightarrow 0$ such that $h_{\ep_i,\infty}$ converges uniformly to a weak solution of \eqref{lp} (up to a rescaling), thereby proving Theorem \ref{thm1} when $d\sigma = \psi d\mathcal{H}^n(\xi)$.
	
The paper is organized as follows. In Section \ref{sec 2}, we recall some basic facts about capillary hypersurfaces in the Euclidean half-space. In Section \ref{sec 3}, we establish the a priori estimates for the normalized flow \eqref{scalarflow}, which guarantee the long-time existence of this flow. In Section \ref{sec 4}, we establish the existence of a solution to the non-even $L^{p}$-Minkowski problem via an approximation argument and complete the proof of Theorem \ref{thm1}. For convenience, we adopt a local frame to express tensors and their covariant derivatives on the spherical cap $\C_\theta$. Throughout, indices appearing as subscripts on tensors indicate covariant differentiation. For instance, given an orthonormal frame $\{e_i\}_{i=1}^n$ on $\C_\theta$, the notation $h_{ij}$ stands for $\nabla^2 h(e_i,e_j)$, and $b_{ij,k}:= \nabla_{e_k}b_{ij}$, and so forth. We employ the Einstein summation convention: repeated indices are implicitly summed over, regardless of whether they appear as upper or lower indices. In cases where ambiguity may arise, summation will be indicated explicitly.

	\section{Preliminary}\label{sec 2}
	Let $M$ be a compact orientable smooth manifold of dimension $n$ with boundary $\partial M$ and let $X: M \to \overline{\mathbb{R}^{n+1}_{+}}$ be a properly embedded smooth hypersurface, i.e.,
	$$
	X(\operatorname{int}M) \subset \mathbb{R}^{n+1}_{+}
	\quad \text{and} \quad
	X(\partial M) \subset \partial \mathbb{R}^{n+1}_{+}.
	$$
	We further assume that $\Sigma = X(M)$ is strictly convex, i.e., $\Sigma$ together with $\partial \mathbb{R}^{n+1}_+$ bounds a convex body and $\Sigma$ has a positive definite second fundamental form. Set $\partial \Sigma = X(\partial M)$.
	Note that $\partial \Sigma$ is a closed, strictly convex hypersurface in $\partial \mathbb{R}^{n+1}_{+}$ (see, e.g., \cite[Corollary 2.5]{mz}). Write $\widehat{\partial\Sigma}$ for the region enclosed by $\partial\Sigma$ in $\partial\mathbb{R}^{n+1}_{+}$.
	
Given a strictly convex capillary hypersurface $\Sigma${, we} parametrize {it} by the inverse capillary Gauss map $X{\colon}\CC\to\Sigma${,} given by
$$X(\xi) = \tilde{\nu}^{-1}(\xi)=\nu^{-1}\circ T^{-1}(\xi)=\nu^{-1}(\xi-\cos\theta e).$$ The capillary support function of $\Sigma$, $h = h_{\Sigma} : \mathcal{C}_\theta \to \mathbb{R}$,
	is defined by
	\begin{align*}\label{support}
		h(\xi) := \<X(\xi),\nu(X(\xi))\> = \<\tilde{\nu}^{-1}(\xi),\xi - \cos \theta\, e\>\ \ \mathrm{for} \ \ \xi \in \mathcal{C}_\theta.
	\end{align*}
	Then $h$ satisfies the capillary boundary condition
	\begin{align*}
		\nabla_{\mu} h = \cot \theta\, h \ \ \text{on}\ \ \partial \mathcal{C}_\theta.
	\end{align*}
	In the special case $\Sigma = \CC$, we have $X(\xi) = \xi$ for all $\xi \in \CC$ and
	\begin{align*}
		h_{\CC}(\xi) &=\< \xi,\xi - \cos \theta e\>=\<\tilde{\nu},\nu\>= 1 + \cos\theta \<\nu,e\> = \ell(\xi).
	\end{align*}
	
	We write
	$$
	\hat{h} = \hat{h}_{\widehat{\Sigma}} : \mathbb{S}^n \to \mathbb{R}
	$$
	for the (standard) support function of the convex body $\widehat{\Sigma}$, defined by
	\begin{align}
		\hat{h}(u) := \max_{x \in \widehat{\Sigma}} \<u, x\>\ \ \mathrm{for} \ \ u \in \mathbb{S}^n.
	\end{align}
In particular, if we restrict to $\mathbb{S}^{n}_{\theta}$, we have
	$$
	h(\xi)=\hat{h}(\xi-\cos\theta\, e)\ \ \mathrm{for} \ \ \xi \in \CC.
	$$
	
	In a local orthonormal frame $\{ e_i \}_{i=1}^n$ on $\mathcal{C}_\theta$ (with respect to the standard metric of $\mathcal{C}_\theta$), the second fundamental form $b_{ij}$ of $\Sigma$ is given by
	\begin{align}
		b_{ij} = \nabla_{ij}^2 h + h \, \delta_{ij},
	\end{align}
	and the Gauss curvature of $\Sigma$ at $X(\xi)$ is
	$$
	\mathcal{K}\big( X(\xi) \big) = \frac{1}{\det\big( \nabla^{2} h(\xi) + h(\xi) I \big)}.
	$$
	The eigenvalues $0<\lambda_{1}\leq \cdots\leq \lambda_{n}$ of matrix $b_{ij}=[\nabla^2 h + h I]_{ij}$ are called the principal radii of curvature of $\Sigma$, where $I$ is the identity matrix. Let
	$$\lambda=\lambda([\nabla^2 h + h I])=(\lambda_{1},\cdots,\lambda_{n}),$$
	and $\sigma_{k}=\sigma_{k}(\lambda)=\sum_{1\leq i_{1}<\cdots<i_{k}\leq n}\lambda_{i_{1}}\cdots\lambda_{i_{k}}$ be the $k$-th elementary symmetric function of $\lambda$.
	
	The following concept is the capillary adaptation of the radial function.
	\begin{definition}
		Given $\widehat{\Sigma} \in \mathcal{K}^{\circ}_{\theta}$, its capillary radial function $\rho_{\widehat{\Sigma}} : \CC \rightarrow [0, \infty)$ is defined by
		$$\rho_{\widehat{\Sigma}}(\xi):=\sup\{s\geq 0\ |\ s\xi \in {\widehat{\Sigma}}\}\ \ \mathrm{for} \ \ \xi \in \CC.$$
	\end{definition}
	The following result will be used in the sequel.
	\begin{lemma}\label{p2}
		Let $K \in  \mathcal{K}^{\circ}_{\theta}$, $\theta \in (0,\frac{\pi}{2 })$. Let $h$ and $\rho$ be its support and capillary radial functions. Assume that $\hat{\xi}_{\max} \in \CC$ and $\xi_{\max} \in \CC$ satisfying $h(\hat{\xi}_{\max})=\underset{\CC}{\max}\ h$ and $\rho(\xi_{\max})=\underset{\CC}{\max}\ \rho$. Then
		$$h(\xi)\geq  h(\hat{\xi}_{\max})\<\xi_{\max},\xi-\cos\theta e\>.$$
	\end{lemma}
	\begin{proof}
If $\<\xi_{\max},\xi-\cos\theta e\>\le0$, the proof is completed since $h(\xi)>0$. Thus throughout the remainder of the proof, we assume $\<\xi_{\max},\xi-\cos\theta e\>>0$.
		By the definition of $h$, we have
		$$h(\xi)=\underset{\hat{\xi} \in \CC}{\sup}\ \rho(\hat{\xi})\<\hat{\xi},\xi-\cos \theta e\>\ \ \mathrm{for} \ \ \xi \in \CC.$$
		Let $\hat{\xi}_{\max} \in \CC$ be such that $h(\hat{\xi}_{\max})=\underset{\CC}{\max}\ h$. Then there exists $\xi_{0} \in \CC$ such that
		\begin{equation}\label{p1}
			h(\hat{\xi}_{\max})=\rho(\xi_{0})\<\xi_{0},\hat{\xi}_{\max}-\cos\theta e\>\leq \rho(\xi_{0})\leq \rho(\xi_{\max}).
		\end{equation}
		On the other hand, 
		\begin{align*}
			h(\xi)&=\underset{\hat{\xi} \in \CC}{\max}\ \rho(\hat{\xi})\<\hat{\xi},\xi-\cos\theta e\>\\
			&\geq \rho(\xi_{\max})\<\xi_{\max},\xi-\cos\theta e\>\\
			&\geq h(\hat{\xi}_{\max})\<\xi_{\max},\xi-\cos\theta e\>,
		\end{align*}
		where we used the fact \eqref{p1} in the second inequality.
	\end{proof}
	
We denote
$$\Gamma :=\{\whs \in \mathcal{K}_{\theta}^{\circ}\ \ |\ \ V(\whs)\geq C\},$$
where $C$ is a positive constant. To show that the limiting capillary convex body belongs to $\mathcal{G}_{\theta}$ in Section \ref{sec 4}, we need the following lemma.
\begin{lemma}[{\cite[Theorem 6.6]{Gauss}}]\label{Gausslimit}
Let $\theta\in(0,\frac{\pi}{2})$. Suppose that $\{\whs_{k}\}_{k\geq1}\subset \Gamma$, and
 $$\lim_{k\rightarrow +\infty}\whs_{k} = \whs_{\star},$$
 in the Hausdorff distance sense. Then $\whs_{\star}\in \mathcal{G}_{\theta}$.
\end{lemma}	
Our goal is to obtain a solution to \eqref{weak} via an approximation argument. To this end, we shall need Blaschke’s selection theorem: \emph{every bounded sequence of convex bodies admits a subsequence that converges, in the Hausdorff metric, to a compact convex set}. We also require the weak convergence of the $k$-th area measure in the classical theory of convex bodies; see, e.g., \cite[Corollary 4.1]{hug} and \cite[Chapter 4]{book-convex-body}.
	\begin{theorem}\label{weakconverge}
		For $k=0,\cdots,n$, the mapping $K \rightarrow S_{k}(K,\cdot)$ on the set of all nonempty compact convex set in $\R^{n+1}$ is translation invariant and continuous with respect to Hausdorff convergence of convex sets and weak convergence of measures on $\S^{n}$.
	\end{theorem}
\begin{remark}\label{re}
 If $\omega \subset\CC$ is a Borel set with $\omega\Subset\operatorname{int}(\CC)$ and $\widehat{\Sigma}\mathrel{{\in}} \mathcal{G_{\theta}}$, then
		$$
		d\widetilde{S}_{k,\theta}(\widehat{\Sigma},\omega)
		= \ell\,dS_k(\widehat{\Sigma},T^{-1}\omega),
		$$
		so on such sets the capillary $k$-th area measure agrees (up to the weight $\ell$) with the restriction of the classical $k$-th area measure of $\widehat{\Sigma}$. For the case $k=n$, $\widehat{\Sigma}\cap\{x_{n+1}=0\}$ contributes to $S_n(\widehat{\Sigma},\cdot)$ only through the direction $-E_{n+1}\notin\mathbb{S}^n_\theta$. Thus, there is no discrepancy between $\widetilde{S}_{n,\theta}(\widehat{\Sigma},\omega)$ and $S_n(\widehat{\Sigma},T^{-1}(\omega))$ for any Borel set $\omega$ satisfying either $\omega\Subset\operatorname{int}(\CC)$ or $\omega\subset\partial\CC$. 
		
{Let $K_i$ be smooth $\theta$-capillary convex bodies converging to $L$ in the Hausdorff metric.
The measures $S_n(K_i,\cdot)$ are supported on the closed set $\S^n_\theta\cup\{-E_{n+1}\}$, so their weak limit $S_n(L,\cdot)$ is also supported there by Theorem~\ref{weakconverge}.
Given $g\in C(\CC)$, choose $G\in C(\S^n)$ equal to $\ell(g\circ T)$ on $\S^n_\theta$ and zero at $-E_{n+1}$. Such an extension exists since the cap and the point are disjoint closed sets.
By definition, $\int_{\CC}g\,d\widetilde S_{n,\theta}(K,\cdot)=\int_{\S^n}G\,dS_n(K,\cdot)$ for $K=K_i$ and $K=L$.
Applying Theorem~\ref{weakconverge} to $G$ thus gives $\widetilde S_{n,\theta}(K_i,\cdot)\rightharpoonup\widetilde S_{n,\theta}(L,\cdot)$.}
\end{remark}

	\section{Non-homogeneous $L^{p}$-Minkowski type problem}\label{sec 3}
In this section we study the flow \eqref{scalarflow}, which we restate here for the reader's convenience:
\begin{equation*}
		\renewcommand{\arraystretch}{1.5}
		\left\{
		\begin{array}{rll}
			\pa_{\tau}h&=\ -\al_{\ep} \psi\phi_{\ep}(h)h^{p}\k+h, &\quad \text{in } \CC \times [0,T^*), \\
			\nabla_{\mu}h&=\ \cot\theta h, &\quad \text{on } \partial \CC \times [0,T^*), \\
			h(\xi,0)&=\ h_{0}(\xi),&\quad \text{in}\ \CC,
		\end{array}	
		\right.
	\end{equation*}

For each sufficiently small $\ep{>0}$, {we consider the} solution $h_{\ep}(\cdot,\tau)$ {of} \eqref{scalarflow} {on the normalized time interval} $[0,T^*)$. We begin by establishing the monotonicity of the functional $\mathcal{J}_{\ep}(\tau)$ along the flow \eqref{scalarflow}. For simplicity, we shall omit the subscript/superscript $\ep$ whenever no confusion can arise. Throughout this paper, the constants $C$ and $C_{\ep}$ may vary from line to line.
\begin{lemma}\label{J}
The functional $\mathcal{J}_{\ep}(\tau)$ is non-increasing along the flow \eqref{scalarflow} and {$\mathcal{J}_{\ep}'(\tau)=0$} if and only if {$h(\cdot,\tau)$} satisfies \eqref{converge} with $c_{\ep}$ replaced by $\al_{\ep}{(\tau)}$.
\end{lemma}
\begin{proof}
Fix $0<\tau<T^*$. By definition, $V(\widehat{\Sigma}_{\tau})$ is constant in time. Hence, by \cite[Theorem 1.1 for $k=0$]{first}, we obtain
$$0=\frac{d}{d\tau}V(\widehat{\Sigma}_{\tau})=\int_{\CC}\frac{\pa_{\tau}h}{\k}d\h.$$
For $1<p<n+1$, we have
\begin{align*}
\frac{d}{d\tau}\mathcal{J}_{\ep}(\tau)&=\int_{\CC}\psi \Phi_{\ep}'(h)\pa_{\tau}hd\h\\
&=\int_{\CC}\psi\phi_{\ep}(h)h^{p-1}(-\al_{\ep} \psi\phi_{\ep}(h)h^{p}\k+h)d\h\\
&=\frac{\eta_{\ep}}{(n+1)V(\widehat{\Sigma}_{0})}\int_{\CC}\left\{\frac{\pa_{\tau}h}{\k}-\frac{(\pa_{\tau}h)^{2}}{\k h}\right\}d\h\\
&=-\frac{\eta_{\ep}}{(n+1)V(\widehat{\Sigma}_{0})}\int_{\CC}\frac{(\pa_{\tau}h)^{2}}{\k h}d\h\leq0,
\end{align*}
and the equality holds if and only if
$$\det(\nabla^{2}h+hI)=\frac{(n+1)V(\widehat{\Sigma}_{0})}{\int_{\CC}\phi_{\ep}(h)\psi h^{p}d\h}\psi\phi_{\ep}(h)h^{p-1}.$$
\end{proof}
 Once monotonicity is established, the long-time existence and convergence of the flow yield a solution to the corresponding equation. We say that $h\in C^{\infty}(\CC)$ is strictly convex if $[\nabla^{2}h+hI]$ is positive definite. Our main result in this section is as follows. 	\begin{theorem}\label{nonhom}
		{Let} $1<p<n+1$, $\theta \in (0,\frac{\pi}{2})${, and} $\psi \in C^{\infty}(\CC)$ be {positive. Then, for every sufficiently small $\ep>0$,} there exists $K_{\ep} \in \mathcal{K}^{\circ}_{\theta}$ such that $h_{K_{\ep}}$ is a positive, smooth, and strictly convex solution to
		\begin{equation}\label{ggb}
		\renewcommand{\arraystretch}{1.5}
		\left\{
		\begin{array}{rll}
			\det(\nabla^{2}h + h I) &=c_{\ep}\psi \phi_{\ep}(h)h^{p-1}, &\quad \text{in } \mathcal{C}_\theta, \\
			\nabla_{\mu} h &= \cot\theta\, h, &\quad \text{on } \partial\mathcal{C}_\theta,
		\end{array}	
		\right.
	\end{equation}
where $\frac{1}{C}\leq c_{\ep}\leq C$ for a constant $C$ independent of $\ep$. If, in addition, $\psi$ is even, $K_{\ep}$ is an even capillary convex body.
	\end{theorem}
	
To prove Theorem \ref{nonhom}, we need several lemmas. Our first lemma provides a uniform upper bound for $h(\cdot,\tau)$.
\begin{lemma}\label{m1}
Let $0<\psi \in C^{\infty}(\CC)$, $\theta \in (0,\frac{\pi}{2})$. Suppose $\Sigma_{\tau}$ is a smooth, strictly convex solution to the flow \eqref{scalarflow}. Then there exists a positive constant $C_{1}$, depending only on $n,p,\theta,\psi$ and $h_{0}$, but independent of $\ep$, such that
\begin{equation}\label{a4}
h(\xi,\tau)\leq C_{1}\ \ \mathrm{for} \ \ (\xi, \tau)\in\CC\times[0,T^*).
\end{equation}
\end{lemma}
\begin{proof}
Since the origin lies in the {relative} interior of the flat side ${\widehat{\partial\Sigma_{\tau}}}\subset \pa\R_{+}^{n+1}$, there exist $R_{\tau}$ and $q_{\tau}\in\overline{\mathbb{R}^{n+1}_{+}}$ such that
$$\frac{1}{R_{\tau}}\widehat{\Sigma}_{\tau}\subseteq \widehat{\CC},\quad q_{\tau}\in \frac{1}{R_{\tau}}\widehat{\Sigma}_{\tau}\cap \CC.$$
Then we have
$$\hat{h}_{\widehat{\Sigma}_{\tau}}(u)=h(T(u),\tau)\geq R_{\tau}\<q_{\tau},u\>\ \ \mathrm{for} \ \ u\in\S^n_{\theta}.$$
{Set $w_{\tau}:=\frac{q_{\tau}}{|q_{\tau}|} \in \S^{n}$ with $\<w_{\tau},E_{n+1}\>\geq 0$, and write $s_+=\max\{s,0\}$.
Since $h(T(u),\tau)>0$ and $q_\tau=|q_\tau|w_\tau$, the preceding
support inequality gives
\begin{equation}\label{a6}
	h^p(T(u),\tau)
	\ge R_\tau^p |q_\tau|^p (w_\tau\cdot u)_+^p \ \ \mathrm{for}\ \  u\in\S^n_\theta.
\end{equation}
We can define a continuous function
$$
G_{\theta,p}(z)
=\int_{\S^n_\theta}(z\cdot u)_+^p\,du \ \ \mathrm{for}\ \  z\in\S^n,
$$
which is strictly positive on the closed
upper hemisphere $\{z\in\S^n:z\cdot E_{n+1}\ge0\}$. Indeed, if
$z\cdot E_{n+1}>0$, then $z\cdot u>0$ in a neighborhood of
$E_{n+1}$. If $z\cdot E_{n+1}=0$, take
$$
u_0=\cos(\theta/2)E_{n+1}+\sin(\theta/2)z.
$$
Then $u_0$ lies in the interior of $\S^n_\theta$ and
$z\cdot u_0=\sin(\theta/2)>0$. By compactness,
$$
C_{\theta,p}
:=\min_{\substack{z\in\S^n\\z\cdot E_{n+1}\ge0}}
G_{\theta,p}(z)>0.
$$
Since $w_\tau\cdot E_{n+1}\ge0$, $|q_\tau|\ge1-\cos\theta>0$ for $\theta\in(0,\frac{\pi}{2})$, and
the translation $T$ preserves spherical area, integration of
\eqref{a6} yields
\begin{equation}\label{a3}
	\int_{\CC} h^p(\xi,\tau)\,d\mathcal H^n(\xi)
	\ge R_\tau^p |q_\tau|^p G_{\theta,p}(w_\tau)
	\ge R_\tau^p(1-\cos\theta)^p C_{\theta,p}.
\end{equation}
}
We now use the monotonicity of $\mathcal{J}_{\varepsilon}(\tau)$ to prove that $\int_{\CC} h^{p}\,d\h$ has an upper bound independent of $\ep$. From the definition of $\phi_{\ep}(s)$, we have
$$\Phi_{\ep}(s)=\int_{0}^{s}\phi_{\ep}(\iota)\iota^{p-1}d\iota\geq \int_{2\ep}^{s}\iota^{p-1}d\iota\geq \frac{s^{p}-(2\ep)^{p}}{p}, \quad s\geq 2\ep,$$
and
$$s^{p}\leq (2\ep)^{p}+p\Phi_{\ep}(s), \quad\ 0<s<2\ep.$$
We thus obtain
\begin{equation}\label{a1}
\int_{\CC}h^{p}d\h\leq p\int_{\CC}\Phi_{\ep}(h)d\h+(2\ep)^{p}|\CC|\leq \frac{p}{\underset{\CC}{\min}\psi}\mathcal{J}_{\ep}(\tau)+(2\ep)^{p}|\CC|.
\end{equation}
Therefore combining \eqref{a1} and the fact $\Phi_{\ep}(s)\leq \frac{s^{p}}{p}$, we conclude
\begin{align}\label{a5}
\int_{\CC}h^{p}d\h&\leq \frac{p}{\underset{\CC}{\min}\psi}\mathcal{J}_{\ep}(\tau)+2^{p}|\CC|\notag\\
&\leq\frac{p}{\underset{\CC}{\min}\psi}\mathcal{J}_{\ep}(0)+2^{p}|\CC|\\
&\leq\frac{\underset{\CC}{\max}\psi}{\underset{\CC}{\min}\psi}\int_{\CC}h_{0}^{p}d\h+2^{p}|\CC|\leq C.\notag
\end{align}
Inequality \eqref{a4} follows directly from \eqref{a5} and \eqref{a3}.
\end{proof}
As an application of Lemma \ref{m1}, we obtain a uniform lower bound for the support function from the evenness of the capillary convex body and the volume-preserving property.
\begin{lemma}\label{lower}
Let $0<\psi \in C^{\infty}(\CC)$, $\theta \in (0,\frac{\pi}{2})$. Suppose $\Sigma_{\tau}$ is an even, smooth, strictly convex solution to the flow \eqref{scalarflow}. Then there exists a positive constant $C$, depending only on $n,p,\theta,\psi$ and $h_{0}$, but independent of $\ep$, such that
\begin{equation*}
\hat h(u)\ge C\ \ \mathrm{for} \ \ (u, \tau)\in\S^{n}_{\theta}\times[0,T^*).
\end{equation*}
More precisely,
$$
\underset{{u\in\S^{n}_{\theta}}}{\min}\hat h(u)\geq \frac{V(\whs_{0})\cos\theta\,(\sin\theta)^n}{\omega_n C_{1}^n},
$$
where $\omega_n$ denotes the volume of the unit ball in $\mathbb{R}^n$.
\end{lemma}
\begin{proof}
Fix $\tau$. For simplicity, write
$$
\whs=\whs_{\tau},\quad \hat{h}=\hat{h}_{\tau}.
$$
First we show that the horizontal projection of ${\whs}$ is uniformly bounded. Let
$\omega\in \S^{n-1}$ and set
$$
u_\omega:=(\sin\theta\,\omega,\cos\theta)\in \S_\theta^{n}.
$$
For every $x=(x',x_{n+1})\in \whs$, the definition of the support function gives
$$
\<x,u_{\omega}\>\leq \hat{h}(u_\omega)\leq C_{1}.
$$
That is,
$$
\sin\theta\, x'\cdot \omega+\cos\theta\,x_{n+1}\leq C_{1}.
$$
Since $\whs\subset \overline{\mathbb{R}^{n+1}_+}$, we have $x_{n+1}\geq 0$. Hence
$$x'\cdot \omega\leq \frac{C_{1}}{\sin\theta}\quad\rm{for}\ \omega\in \S^{n-1}.$$
Taking $\omega=x'/|x'|$ when $x'\ne0$, we obtain $|x'|\leq \frac{C_{1}}{\sin\theta}$.
Thus
$$
\whs\subset B^n_{\frac{C_{1}}{\sin\theta}}(0)\times [0,\infty).
$$
Now define $m:=\underset{\S_{\theta}^{n}}{\min}\hat{h}(u)$. Since $\S_\theta^{n}$ is compact and $\hat{h}$ is continuous, there exists $
u_0=(a,b)\in \S_\theta^{n}$ such that $\hat{h}(u_0)=m$. Here $a\in\mathbb{R}^n$, $b\in\mathbb{R}$, and $b\geq \cos\theta>0$.

By the evenness assumption, the reflected direction $\bar{u}_0:=(-a,b)$ also satisfies $\bar{u}_0\in \S_\theta^{n}$, and
$$
\hat{h}(\bar{u}_0)=\hat{h}(u_0)=m.
$$
For every $x=(x',x_{n+1})\in \whs$, the two support inequalities give
$$
a\cdot x'+b x_{n+1}\leq m, \quad \text{and}\quad-a\cdot x'+b x_{n+1}\leq m.
$$
Adding these two inequalities, we get $2b x_{n+1}\leq 2m$.
Therefore
$$
x_{n+1}\leq \frac{m}{b}\leq \frac{m}{\cos\theta}.
$$
Consequently,
$$
\whs\subset B^n_{\frac{C_{1}}{\sin\theta}}(0)\times\left[0,\frac{m}{\cos\theta}\right].
$$
Taking volumes yields
$$
V(\whs_{0})=V(\whs_{\tau})\leq\left|B^n_{\frac{C_{1}}{\sin\theta}}(0)\right|\frac{m}{\cos\theta}.
$$
Rearranging gives
$$
m\geq\frac{V(\whs_{0})\cos\theta\,(\sin\theta)^n}{\omega_n C_{1}^n}.
$$
Since $m=\underset{\S^{n}_{\theta}}{\min}\hat{h}(u)$, the desired lower bound follows.
\end{proof}

\begin{lemma}\label{ggb1}
Let $\psi$, $h_{0}$, and $h(\cdot,\tau)$ be as in Lemma \ref{m1}, $\theta \in (0,\frac{\pi}{2})$. Then, there is a positive constant $C$ depending only on $p,n,\psi,\theta$ and $h_{0}$, but independent of $\ep$, such that
\begin{equation}\label{b1}
	C^{-1}\leq\eta_{\ep}(\tau)\leq C\ \ \mathrm{for} \ \ \tau\in[0,T^*).
\end{equation}
\end{lemma}
\begin{proof}
Let $V_0=V(\whs_0)>0$. By the choice of $R_\tau$ in the proof of
Lemma~\ref{m1}, we have $\whs_\tau\subseteq R_\tau\widehat{\CC}$.
Since the normalized flow preserves volume,
$$
 V_0=V(\whs_\tau)\leq R_\tau^{n+1}V(\widehat{\CC}).
$$
Combining this with \eqref{a3} gives
$$
 \int_{\CC}h^p(\xi,\tau)\,d\mathcal H^n(\xi)
 \geq (1-\cos\theta)^p C_{\theta,p}
       \left(\frac{V_0}{V(\widehat{\CC})}\right)^{p/(n+1)}
 =: A>0.
$$
The constant $A$ is independent of $\tau$ and $\ep$.
Set $D_\tau=\{\xi\in\CC:h(\xi,\tau)\geq 2\ep\}$.
On $D_\tau$ we have $\phi_\ep(h)=1$, while on its complement
$h^p\leq(2\ep)^p$. Since $\phi_\ep$ is positive everywhere,
 \begin{equation*}
 \eta_\ep(\tau)
 \geq (\underset{\CC}{\min}\psi)
        \int_{D_\tau}h^p\,d\mathcal H^n
 \geq (\underset{\CC}{\min}\psi)
        \big(A-(2\ep)^p\mathcal H^n(\CC)\big).
 \end{equation*}
Choose $\ep$ small enough so that
$(2\ep)^p\mathcal H^n(\CC)\leq A/2$. Then
$\eta_\ep(\tau)\geq (A/2)\underset{\CC}{\min}\psi$.
The second inequality in \eqref{b1} is an immediate consequence of Lemma \ref{m1}.
\end{proof}

\begin{lemma}\label{lem1}
Let $\psi$, $h_{0}$, and $h(\cdot,\tau)$ be as in Lemma \ref{m1}, $\theta \in (0,\frac{\pi}{2})$. Then, there is a positive constant $C_{\ep}$ depending only on $\ep,p,k,n,\psi,\theta$ and $h_{0}$, such that
\begin{equation*}
	\underset{\CC}{\min}\ h(\cdot,\tau)\geq C_{\ep}\ \ \mathrm{for} \ \ (\xi,\tau) \in \CC\times [0,T^*).
\end{equation*}
	\end{lemma}
	\begin{proof}
The boundary condition $\nabla_{\mu}h=\cot\theta h$ together with the Hopf boundary point lemma implies that the minimum of $h$ is attained either at $\tau=0$ or at some interior point $\xi_{0} \in \CC\setminus\pa \CC$. We shall show that
\begin{equation}\label{c1}
	\underset{\CC}{\min}\ h(\cdot,\tau) \geq {\min}\left\{\ep,\ \underset{\CC}{\min}\ h(\cdot,0),\ \Big(\frac{C}{\underset{\CC}{\max}\ \psi}\Big)^{\frac{1}{\ep}}\right\}.
\end{equation}
		To this end, fix $\tau \in [0,T^*)$ and define
		$$\tilde{h}(\tau)=\underset{{\xi\in}\CC}{\min}\ {h(\xi,\tau)=}h(\xi_{0},\tau).$$
		If $\tilde{h}(\tau)\geq \ep$, then \eqref{c1} holds trivially. We may therefore assume $\tilde{h}(\tau)< \ep$. By \eqref{cut}, one has
		$$\phi_{\ep}(\tilde{h})=\tilde{h}^{n+1-p+\ep}.$$
		From \eqref{scalarflow}, $\nabla{h(\xi_{0},\tau)}=0$, and $\nabla^{2}{h(\xi_{0},\tau)}\geq0$ we obtain
		$$\pa_{\tau}\tilde{h}\geq \Big(-\al_{\ep} \psi(\xi_{0})\tilde{h}^{\ep}+1\Big)\tilde{h}.$$
		This implies either $\pa_{\tau}\tilde{h}\geq0$ or $\tilde{h}> \Big(\frac{C}{\underset{\CC}{\max}\ \psi}\Big)^{\frac{1}{\ep}}$; in either case, \eqref{c1} holds.
	\end{proof}
The next lemma provides the $C^{1}$ estimate, which follows from convexity.
	\begin{lemma}\label{lem-c1est}
		Let $\psi$, $h_{0}$, and $h(\cdot,\tau)$ be as in Lemma \ref{m1}, $\theta \in (0,\frac{\pi}{2})$. Then, there is a positive constant $C$ depending only on $n,p,\psi,\theta$ and $h_{0}$, such that
		\begin{equation}\label{c11}
			|\nabla h(\xi,\tau)| \leq C\ \ \mathrm{for} \ \ (\xi,\tau)\in \mathcal{C}_{\theta}\times[0,T^*).
		\end{equation}
	\end{lemma}
	\begin{proof}
		Define the function
		\begin{equation*}
		\tilde{\rho}:=|\nabla h|^{2}+h^{2}.
		\end{equation*}
		For any fixed $\tau\in[0,T^*)$, suppose that $\tilde{\rho}$ attains its maximum value at some point, say $\xi_{0}\in\mathcal{C}_{\theta}$.
		
		\noindent
		\textbf{Case $1$}. If $\xi_{0}\in\mathcal{C}_{\theta} \backslash \partial\mathcal{C}_{\theta}$, by the maximal condition,
		\begin{equation*}
			0=\nabla_{e_{i}}\tilde{\rho}=2\sum\limits_{k=1}^{n}h_{k}h_{ki}+2hh_{i},\quad \mathrm{for}~1\leq i\leq n,
		\end{equation*}
		since $\nabla^{2}h+h\sigma>0$, we obtain $\nabla h(\xi_{0},\tau)=0$.
		
		\noindent
		\textbf{Case $2$}. {At} $\xi_{0}\in\partial\mathcal{C}_{\theta}$, choose an orthonormal {basis} $\{e_{\alpha}\}_{\alpha=1}^{n-1}$ of ${T_{\xi_{0}}\partial}\mathcal{C}_{\theta}$ {and set} $e_{n}=\mu$.
		From \cite[Proposition 2.8]{M-W-W}, we know that $h_{n\alpha}(\xi_{0},\tau)=0$. Using the maximal condition again, we have
		\begin{equation*}
			0=\nabla_{e_{\alpha}}\tilde{\rho}=2\sum\limits_{i=1}^{n}h_{i}h_{i\alpha}+2hh_{\alpha},
		\end{equation*}
		which implies
		\begin{equation*}
			(\nabla_{e_{\alpha}}h)(\xi_{0},\tau)=0.
		\end{equation*}
		Combining this with the boundary condition $\nabla_{\mu}h=\cot\theta h$, we obtain
		\begin{equation*}
			\tilde{\rho}\leq h_{n}^{2}(\xi_{0},\tau)+h^{2}(\xi_{0},\tau)=(1+\cot^{2}\theta)h^{2}(\xi_{0},\tau).
		\end{equation*}
		Together with Lemma \ref{m1}, this yields \eqref{c11} and the proof is complete.
	\end{proof}
	
	The following lemma establishes a lower bound for the Gauss curvature $\k$.
	\begin{lemma}\label{lem3}
		Let $\psi$, $h_{0}$, $h(\cdot,\tau)$ be as in Lemma \ref{m1} and $\theta \in (0,\frac{\pi}{2})$. Then, there is a positive constant $C_{\ep}$ depending only on $\ep,k,n,p,\psi,\theta$ and $h_{0}$, such that
		\begin{equation}
			\k\geq C_{\ep}\ \ \mathrm{for} \ \ (\xi,\tau) \in \CC\times[0,T^*).
		\end{equation}
	\end{lemma}
	\begin{proof}
		Set $\Psi:=\al_{\ep} \psi\phi_{\ep}(h)h^{p}\k = h-\pa_{\tau}h$ and $Q:=\Psi/h = 1-\frac{\pa_{\tau}h}{h}$. A direct computation yields
		$$\nabla_{\mu}Q\vert_{\pa\CC}=\nabla_{\mu}(1-\frac{\pa_{\tau}h}{h})=(-\frac{\cot\theta h_{\tau}}{h}+\frac{\nabla_{\mu}h h_{\tau}}{h^{2}})=0,$$
where we used the fact $\nabla_{\mu}h=\cot\theta h$ on $\pa\CC$. Consequently,
		$$\nabla_{\mu}\Psi\vert_{\pa\CC}=h\nabla_{\mu}Q+Q\nabla_{\mu}h=\cot\theta \Psi.$$
		We consider the following auxiliary function
		$$W:=\log (\psi^{-1}\phi_{\ep}^{-1}\k^{-1})-N \log h,$$
		where $N>0$ is a constant to be determined later.
		
		\noindent
		\textbf{Step $1$}. For any $0<\tau<T^*$,
		\begin{align*}
			\nabla_{\mu}W\vert_{\pa\CC}&=-\nabla_{\mu}\Big(\log \frac{\Psi}{\al_{\ep} h^{p}}\Big)-N\frac{\nabla_{\mu}h}{h}\\
			&=-\frac{\al_{\ep} h^{p}}{\Psi}\Big(\frac{\nabla_{\mu}\Psi}{\al_{\ep} h^{p}}-\frac{\al_{\ep} p\Psi h^{p-1}\nabla_{\mu}h}{h^{2p}\al_{\ep}^{2}}\Big)-N\th\\
			&=(p-1-N)\cot\theta<0,
		\end{align*}
		provided $N>p-1$.
By the Hopf boundary point lemma, $W$ attains its maximum value either at $\tau=0$ or at some interior point $\xi_{0} \in \mathcal{C}_{\theta} \backslash \partial\mathcal{C}_{\theta}$.
		
		\noindent
		\textbf{Step $2$}. Now, take a local orthonormal frame $\{e_{i}\}_{i=1}^{n}$ around $\xi_{0}$ such that $b_{ij}$ is diagonal. At the point $\xi_{0}$, let $A:=\psi\phi_{\ep}\k$,
		\begin{equation}\label{1}
			\nabla_{i}W=-\frac{A_{i}}{A}-N\frac{h_{i}}{h}=0,
		\end{equation}
		and
		\begin{equation}\label{2}
			\nabla^{2}_{ii}W=-\frac{A_{ii}}{A}+\frac{A_{i}^{2}}{A^{2}}-N\frac{h_{ii}}{h}+N\frac{h_{i}^{2}}{h^{2}}\leq 0,
		\end{equation}
		which implies
		\begin{equation}\label{3}
			-A_{ii}\leq (-N^{2}-N)A\frac{h_{i}^{2}}{h^{2}}+AN\frac{h_{ii}}{h},
		\end{equation}
		where we used the fact \eqref{1}. On the one hand,
		\begin{align*}
			\pa_{\tau}W=&-\frac{\pa_{\tau}A}{A}-N\frac{\pa_{\tau}h}{h}\\
			=&-\frac{\phi_{\ep}'}{\phi_{\ep}}{h_{\tau}}+\frac{\pa_{\tau}\sigma_{n}}{\sigma_{n}}-N+\frac{N\Psi}{h}\\
			=&-\frac{\phi_{\ep}'}{\phi_{\ep}}{h_{\tau}}-N+\frac{N\Psi}{h}+b^{ii}(h_{\tau ii}+h_{\tau}).
		\end{align*}
		On the other hand, we calculate
		\begin{align*}
			h_{\tau ii}+h_{\tau}=&\nabla_{ii}^{2}(-\al_{\ep} h^{p}A+h)+h-\Psi\\
			=&-\al_{\ep} p(p-1)h^{p-2}Ah_{i}^{2}-\al_{\ep} ph^{p-1}Ah_{ii}-2\al_{\ep} ph^{p-1}h_{i}A_{i}-\al_{\ep} h^{p}A_{ii}+h_{ii}+h-\Psi\\
			\leq&-\al_{\ep} p(p-1)h^{p-2}Ah_{i}^{2}-\al_{\ep} ph^{p-1}A(b_{ii}-h)+\al_{\ep} h^{p}\Big((-N-N^{2})A\frac{h_{i}^{2}}{h^{2}}+AN\frac{b_{ii}-h}{h}\Big)\\
			&+b_{ii}+2\al_{\ep} ph^{p-1}AN\frac{h_{i}^{2}}{h}-\al_{\ep} h^{p}A\\
			=&\al_{\ep} h_{i}^{2}h^{p-2}A\Big(2pN-p(p-1)-N-N^{2}\Big)+b_{ii}\Big(\al_{\ep} ANh^{p-1}+1-\al_{\ep} pAh^{p-1}\Big)\\
			&+\al_{\ep} h^{p}A(p-N-1),
		\end{align*}
		where we used \eqref{1} and \eqref{3}. Simplifying, we obtain
		\begin{align*}
			\pa_{\tau}W&\leq (-\frac{\phi_{\ep}'}{\phi_{\ep}}{h}-N+n)+\al_{\ep} Ah^{p-1}\Big(nN+N-np{+h\frac{\phi_{\ep}'}{\phi_{\ep}}}\Big)+\al_{\ep} b^{ii}Ah^{p}(p-N-1)\\
			+&\al_{\ep} h_{i}^{2}b^{ii}h^{p-2}A\Big(2pN-p(p-1)-N-N^{2}\Big).
		\end{align*}
If $\underset{\CC}{\max}\ {W} \rightarrow \infty$, i.e., $\underset{\CC}{\min}\ A \rightarrow 0$, the right-hand side of the above inequality becomes strictly negative for $N$ sufficiently large. Consequently, $A$ is uniformly bounded away from zero, and hence the Gauss curvature $\k$ is also uniformly bounded away from zero.
	\end{proof}
We now turn to the upper bound for the Gauss curvature $\k$.
	\begin{lemma}\label{lem4}
		Let $\psi$, $h_{0}$, $h(\cdot,\tau)$ be as in Lemma \ref{m1} and $\theta \in (0,\frac{\pi}{2})$. Then, there is a positive constant $C_{\ep}$ depending only on $\ep,n,p,\psi,{\theta}$ and $h_{0}$, such that
		\begin{equation}
			\k\leq C_{\ep}\ \ \mathrm{for} \ \ (\xi,\tau) \in \CC\times[0,T^*).
		\end{equation}
	\end{lemma}
	\begin{proof}
		We apply the maximum principle to the function
		\begin{equation}\label{d1}
			P:=\frac{-h_{\tau}}{h-c_{0}},
		\end{equation}
		where
		$$c_{0}:=\frac{1}{2}\inf_{\CC\times[0,T^*)}\ h(\xi,\tau)>0.$$
		
		\noindent
		\textbf{Step $1$}. For any $0<\tau<T^*$, at the point $\xi_{0} \in \pa\CC$ {with $P>0$}, we have
		$$\nabla_{\mu}P=\frac{-h_{\tau\mu}}{h-c_{0}}+\frac{h_{\tau}h_{\mu}}{(h-c_{0})^{2}}=\frac{-c_{0}\th P}{h-c_{0}}<0.$$
By the Hopf boundary point lemma, $P$ attains its {positive} maximum value either at $\tau=0$ or at some interior point $\xi_{0} \in \mathcal{C}_{\theta} \backslash \partial\mathcal{C}_{\theta}$.
		
		\noindent
		\textbf{Step $2$}. At the point $\xi_{0}$, we have
		\begin{equation}\label{d2}
			0=\nabla_{i}P=\frac{-h_{\tau i}}{h-c_{0}}+\frac{h_{\tau}h_{i}}{(h-c_{0})^{2}},
		\end{equation}
		\begin{align}\nonumber
			0\geq\nabla_{ii}^{2}P&=\frac{-h_{\tau ii}}{h-c_{0}}+\frac{2h_{\tau i}h_{i}+h_{\tau}h_{ii}}{(h-c_{0})^{2}}-\frac{2h_{\tau}h_{i}^{2}}{(h-c_{0})^{3}}\\ \label{d3}
			&=\frac{-h_{\tau ii}}{h-c_{0}}+\frac{h_{\tau}h_{ii}}{(h-c_{0})^{2}},
		\end{align}
		where we used \eqref{d2}. The \eqref{d3} implies that
		\begin{equation}\label{d4}
			-h_{\tau ii}-h_{\tau}\leq \frac{-h_{\tau}}{h-c_{0}}(h_{ii}+h-c_{0})=P(b_{ii}-c_{0}).
		\end{equation}
		By direct calculation, we have
		\begin{align*}
			\pa_{\tau}P&=\frac{-h_{\tau\tau}}{h-c_{0}}+\frac{h_{\tau}^{2}}{(h-c_{0})^{2}}=\frac{\pa_{\tau}\Psi}{h-c_{0}}+P^{2}+P\\
			&=\frac{\Psi}{h-{c_{0}}}\Big(\frac{\k_{\tau}}{\k}+p\frac{h_{\tau}}{h}+\frac{\phi_{\ep}'}{\phi_{\ep}}h_{\tau}-\frac{\int_{\CC}(p\phi_{\ep}\psi h^{p-1}+\phi_{\ep}'h^{p}\psi)h_{\tau}d\h}{\eta_{\ep}}\Big)+P^{2}+P.
		\end{align*}
		In view of \eqref{d4}, we have
		$$\k_{\tau}=\pa_{\tau}\sigma_{n}^{-1}=-\sigma_{n}^{-2}\sigma_{n}^{ij}(h_{\tau ij}+h_{\tau}{\delta_{ij}})\leq \k P(n-c_{0}b^{ii})\leq n\k P(1-c_{0}\k^{\frac{1}{n}}),$$
		where we used $\sum_{i}b^{ii}\geq n(\prod_{i}b^{ii})^{\frac{1}{n}}$ and $\sigma_{n}^{ij}=\sigma_{n}b^{ij}$. This yields
		\begin{align*}
			\pa_{\tau}P\leq& (P+\frac{h}{h-c_{0}}){\Big(}nP(1-c_{0}\k^{\frac{1}{n}})-\frac{pP(h-c_{0})}{h}-P(h-c_{0})\frac{\phi_{\ep}'(h)}{\phi_{\ep}(h)}\\
			&+\frac{\int_{\CC}(p\phi_{\ep}\psi h^{p-1}+\phi_{\ep}'h^{p}\psi)P(h-c_{0})d\h}{\eta_{\ep}}{\Big)}+P^{2}+P\\
			\leq& -C\k^{\frac{1}{n}}P^{2}-C\k^{\frac{1}{n}}P+CP+CP^{2},\\
		\end{align*}
		where we used the bounds on $\psi,\phi_{\ep},\phi_{\ep}',h$ and $|\nabla h|$. If $\k$ is sufficiently large, then
		\begin{equation*}
			\partial_{\tau}P<0.
		\end{equation*}
		This contradicts the assumption that $P$ attains a maximum at $\xi_{0}$ at time $\tau$, unless $\k$ is uniformly bounded from above. This establishes the desired upper bound for $\k$.
	\end{proof}
	
The next lemma shows that the principal curvatures of the hypersurface are bounded.
	\begin{lemma}\label{lem5}
		Let $\psi$, $h_{0}$, and $h(\cdot,\tau)$ be as in Lemma \ref{m1}, $\theta \in (0,\frac{\pi}{2})$. Then, there is a positive constant $C_{\ep}$ depending only on $\ep,p,n,\psi,\theta$ and $h_{0}$, such that
		\begin{equation}
			\frac{1}{C_{\ep}}\leq\kappa_{i}\leq C_{\ep}\ \ \mathrm{for} \ \ (\xi,\tau) \in \CC\times[0,T^*).
		\end{equation}
	\end{lemma}
	\begin{proof}
It suffices to bound the sum of the principal radii of curvature
from above. Such a bound gives a positive lower bound for each
principal curvature. In fact, their product is bounded from above
by Lemma~\ref{lem4}, each principal curvature is then also bounded
from above. To this end, we apply the maximum principle to the auxiliary function
		$$W:=\sigma_{1}(\lambda)+\frac{\A}{2}|\nabla h|^{2},$$
		where $\A>0$ is a constant to be determined later. Suppose that $\sigma_{1}\gg1$; otherwise, we are done. {At a maximum point $\xi_{0}$ of $W$, choose} a local orthonormal frame $\{e_{i}\}_{i=1}^{n}$ {in which} $b_{ij}$ is diagonal at {$\xi_{0}$. If $\xi_{0}\in\partial\mathcal{C}_{\theta}$, take} $e_{n}=\mu$.
		
		\noindent
		\textbf{Step $1$}. At the point $\xi_{0} \in \pa\CC$, we have
		\begin{align}\nonumber
			\nabla_{\mu}W\vert_{\pa\CC}&=\nabla_{\mu}b_{\mu\mu}+\sum_{\al=1}^{n-1}\nabla_{\mu}b_{\al\al}+\A\cot\theta\,{h}\,h_{\mu\mu}\\ \label{c24}
			&=\nabla_{\mu}b_{\mu\mu}+\sum_{\al=1}^{n-1}\cot\theta(b_{\mu\mu}-b_{\al\al})+\A\cot\theta\,{h}\,h_{\mu\mu}\\
			&\leq n\cot\theta b_{\mu\mu}-\cot\theta\sigma_{1}(\lambda)+\nabla_{\mu}b_{\mu\mu}+\A C_{2}\cot\theta b_{\mu\mu},\nonumber
		\end{align}
		where we used the fact
		$$h_{\mu \be}=0,\ \ \ \mathrm{and}\ \ \nabla_{\mu}b_{\be\be}=\cot\theta(b_{\mu\mu}-b_{\be\be})$$
		for all $1\leq \be\leq n-1$ (see \cite[Proposition 2.4]{M-W-W} and \cite[Eq.\ (3.1)]{hu3}, respectively). On the one hand, we have
		$$\nabla_{\mu}\Psi\vert_{\pa\CC}=\nabla_{\mu}\k(\al_{\ep} h^{p}\psi\phi_{\ep})+\k\nabla_{\mu}(\al_{\ep} h^{p}\psi\phi_{\ep})=\cot\theta(\al_{\ep} \k\psi\phi_{\ep}h^{p}),$$
		which implies
		\begin{equation}\label{d7}
			\frac{\nabla_{\mu}\k}{\k}=\cot\theta-(\frac{\psi_{\mu}}{\psi}+p\cot\theta+\frac{\phi_{\ep}'}{\phi_{\ep}}\cot\theta h).
		\end{equation}
		On the other hand,
		\begin{align}\label{d8}
			\nabla_{\mu}\k&=-\sigma_{n}^{-2}\sigma_{n}^{ii}(b_{ii,\mu})\\
			&=-\k\Big(b^{\mu\mu}\nabla_{\mu}b_{\mu\mu}+b^{\be\be}\cot\theta(b_{\mu\mu}-b_{\be\be})\Big).\nonumber
		\end{align}
		From \eqref{d7} and \eqref{d8}, we obtain
		\begin{equation}\label{d9}
			\nabla_{\mu}b_{\mu\mu}=(n-2+p)\th b_{\mu\mu}+(\frac{\psi_{\mu}}{\psi}+\frac{\phi_{\ep}'}{\phi_{\ep}}\cot\theta h)b_{\mu\mu}-\th b_{\mu\mu}^{2}b^{\be\be}
		\end{equation}
		Substituting \eqref{d9} into \eqref{c24}, we have
		$$\nabla_{\mu}W\leq \th(-\sigma_{1}+c_{2}b_{\mu\mu}-c_{3}b_{\mu\mu}^{\frac{2n-1}{n-1}}),$$
		where we used $$\sum_{\be}b^{\be\be}\geq(n-1)(\prod_{\be}b^{\be\be})^{\frac{1}{n-1}}=(n-1)\sigma_{n}^{\frac{-1}{n-1}}b_{\mu\mu}^{\frac{1}{n-1}}$$ and the {upper bound for} $\sigma_{n}(\lambda)$ {from Lemma~\ref{lem3}}.
		
		\textbf{Case $1$}. If $\sigma_{1}\geq c_{2}b_{\mu\mu}$, then $\nabla_{\mu}W<0$.
		
		\textbf{Case $2$}. If $\sigma_{1}< c_{2}b_{\mu\mu}$, then
		\begin{align*}
			\nabla_{\mu}W&\leq \th b_{\mu\mu}(c_{2}-c_{3}b_{\mu\mu}^{{\frac{n}{n-1}}})\\
			&\leq  \th b_{\mu\mu}(c_{2}-c_{4}\sigma_{1}^{{\frac{n}{n-1}}})\\
			&< 0
		\end{align*}
		provided that $\sigma_{1}\gg1$. Thus the maximum of $W$ must be attained at some point $\xi_{0} \in \mathcal{C}_{\theta} \backslash \partial\mathcal{C}_{\theta}$.
		
		\noindent
		\textbf{Step $2$}. For the standard metric on the spherical cap $\CC$, we have the commutator formula and the Simons equation
		$$h_{kij}=h_{{kji}}+h_{k}\delta_{ij}-h_{j}\delta_{ki},\ \ \ \ \ b_{ii,jj}=b_{jj,ii}+b_{ii}-b_{jj}.$$

		At $\xi_{0}$, we calculate
		$$0=\nabla_{i}W=b_{jj,i}+\A h_{j}h_{ij},$$
		and
		\begin{equation}\label{l1}
			0\geq \nabla_{ii}^{2}W=b_{jj,ii}+\A h_{ij}^{2}+\A h_{j}h_{iji}.
		\end{equation}
		Set $Z:= \log (h-h_{\tau})=\log \k+g$, where $g=\log(\al_{\ep}\psi\phi_{\ep}h^{p})$. Taking the covariant derivative of $Z$ yields
		\begin{align}\label{l3}
			Z_{j}&=\frac{h_{j}-h_{\tau j}}{\Psi}=-b^{ik}b_{ik,j}+g_{{j}}\\ \nonumber
			&=-b^{ii}(h_{iji}+h_{i}\delta_{ij})+g_{j},
		\end{align}
		where we used the commutator formula. We also have
		\begin{equation}\label{l2}
			Z_{jj}=\frac{-h_{\tau jj}+h_{jj}}{\Psi}-(\log\Psi)_{{j}}^{2}=b^{kk}b^{ii}b_{ik,j}^{2}-b^{ii}(b_{jj,ii}-b_{jj}+b_{ii})+g_{jj},
		\end{equation}
		where we used the Simons equation.
		We also have that
		\begin{equation}\label{l4}
			\sum_{j}Z_{j}h_{j}=-b^{ii}(h_{iji}h_{j}+h_{i}^{2}){+g_{j}h_{j}}=\frac{-h_{j\tau}h_{j}+|\nabla h|^{2}}{\Psi}.
		\end{equation}
		Together with \eqref{l1}, \eqref{l2}, \eqref{l4} and \eqref{l3}, we get
		\begin{align*}
			\frac{\pa_{\tau}W}{\Psi}=&\sum_{j}\frac{h_{\tau jj}-h_{jj}+(h_{jj}+h)-(h-h_{\tau})}{\Psi}+\A\sum_{j}\frac{h_{j}h_{j\tau}}{\Psi}\\
			=&-(\log \Psi)_{i}^{2}-b^{kk}b^{ii}b_{ik,j}^{2}+b^{ii}b_{jj,ii}+n^{2}-n-b^{ii}\sigma_{1}+\frac{\sigma_{1}}{\Psi}-\Delta g+\A\frac{h_{j}h_{j\tau}}{\Psi}\\
			\leq&b^{ii}\(-\A(b_{ii}-h)^{2}-\A h_{j}h_{iji}\)+n(n-1)-b^{ii}\sigma_{1}+\frac{1}{\Psi}\sigma_{1}+\A\frac{h_{j}h_{j\tau}}{\Psi}-\Delta g\\
			\leq&-\A b^{ii}(b_{ii}-h)^{2}+n(n-1)-b^{ii}\sigma_{1}+\frac{1}{\Psi}\sigma_{1}+\A b^{ii}h_{i}^{2}+\frac{\A|\nabla h|^{2}}{\Psi}-\A h_{j}g_{j}-\Delta g.
		\end{align*}
Therefore, for some constant $C$ depending only on ${\lVert\log\phi_{\ep}\rVert_{C^{2}([C_{\ep},C_{1}])}}$, $||\psi||_{C^{2}(\CC)}$, $||h||_{C^{1}(\CC)}$, $\ep$, and $h_{0}$, but independent of $\tau$, we have
		\begin{equation}\label{l6}
			\frac{\pa_{\tau}W}{\Psi}\leq C+C\A+(C-\A)\sigma_{1}+(C\A-\sigma_{1})\sum_{i}b^{ii}.
		\end{equation}
		Since $\Psi$ is positive and uniformly bounded from above, if $\underset{\CC}{\max}\ W\rightarrow\infty$ (i.e., $\underset{\CC}{\max}\ \sigma_1\rightarrow\infty$), then for $\A$ sufficiently large the right-hand side of \eqref{l6} becomes strictly negative, forcing $\pa_\tau W<0$ at the maximum point of $W$. This contradicts the assumption that $W$ attains an interior maximum. Hence $\sigma_{1}$ must remain uniformly bounded above. In particular, this yields a uniform lower bound for the principal curvatures of $\Sigma_{\tau}$.
	\end{proof}
	
We are now ready to prove Theorem \ref{nonhom}.
	
	\begin{proof}[\textbf{Proof of Theorem \ref{nonhom}}]
		Let $\whs_{0} \in \mathcal{K}^{\circ}_{\theta}$ be a capillary convex body with $M_{0}={\overline{\pa\whs_{0}\cap\R^{n+1}_{+}}}$ being a compact, smooth and strictly convex capillary hypersurface. {For each sufficiently small $\varepsilon>0$}, we deform $M_{0}$ along the flow \eqref{reflow}, and let $h_{\ep}(\cdot,\tau)$ be the support function of $M^{\ep}_{\tau}$, and $\whs^{\ep}_{\tau}$ be the convex body enclosed by $M^{\ep}_{\tau}$ and $\partial\R^{n+1}_{+}$.
Standard parabolic theory for Neumann boundary value problems guarantees the short-time existence of the flow \eqref{reflow}. Moreover, combining \cite[Theorem 6.1, 6.4 and 6.5]{D88} and \cite[Theorem 14.23]{L96} with the uniform estimates established in Section \ref{sec 3} for the normalized solution of \eqref{reflow}, we obtain the long time existence and $C^{\infty}$-smoothness of solutions for the flow \eqref{reflow}.

{By the uniform estimates, every sequence $\tau_i\to\infty$ admits a subsequence along which $h_{\ep}(\cdot,\tau_i)$ converges smoothly to a positive function $h_{\ep,\infty}$.
By Lemma~\ref{lem5}, the principal radii are uniformly bounded below by $C_{\ep}^{-1}$, so $\nabla^{2}h_{\ep,\infty}+h_{\ep,\infty}I\geq C_{\ep}^{-1}I$.
To obtain a stationary limit, we integrate the identity in the proof of Lemma~\ref{J}. Since $\mathcal{J}_{\ep}\geq0$, we have
$$\int_0^\tau \frac{\eta_{\ep}(s)}{(n+1)V(\widehat{\Sigma}_0)}
\int_{\CC}\frac{|\pa_s h_{\ep}|^2}{\k h_{\ep}}\,d\h\,ds
=\mathcal{J}_{\ep}(0)-\mathcal{J}_{\ep}(\tau)\leq\mathcal{J}_{\ep}(0).$$
By Lemma~\ref{ggb1} and the uniform upper bounds for $\k$ and $h_{\ep}$, we may therefore choose $\tau_i\to\infty$ such that $\|\pa_{\tau}h_{\ep}(\cdot,\tau_i)\|_{L^2(\CC)}\to0$.
Along a smoothly convergent subsequence of these times, the right-hand side of the evolution equation in \eqref{scalarflow} converges uniformly, so the $L^2$ estimate forces its limit to vanish.
The boundary condition also passes to the limit, so $h_{\ep,\infty}$ solves \eqref{ggb} with $c_{\ep}$ given by}
$$\lim_{\tau_{i}\rightarrow \infty}\frac{(n+1)V(\widehat{\Sigma}_{0})}{\int_{\CC}\phi_{\ep}(h)\psi h^{p}d\h}=\lim_{\tau_{i}\rightarrow \infty}\frac{(n+1)V(\whs_{0})}{\eta_{\ep}}=c_{\ep}.$$
{By Lemma~\ref{ggb1}, we have $C^{-1}\leq c_{\ep}\leq C$ for some $C>0$ independent of $\ep$.}

In addition, if both $\psi$ and the initial capillary convex body $\whs_{0}$ are even, then the capillary convex bodies $\whs_{\infty}^{\ep}$ corresponding to the support function $h_{\ep,\infty}$ remain even.
\end{proof}
To consider the even case of Theorem \ref{thm1}, we consider the following general curvature equation:
\begin{equation}\label{Orlicz}
		\renewcommand{\arraystretch}{1.5}
		\left\{
		\begin{array}{rll}
			\det(\nabla^{2}h + h g) &= f(\xi,h), &\quad \text{in } \mathcal{C}_\theta, \\
			\nabla_{\mu} h &= \cot\theta\, h, &\quad \text{on } \partial\mathcal{C}_\theta,
		\end{array}	
		\right.
	\end{equation}
where $f(\xi,h)$ is a $C^{2}$-smooth positive function. We can establish the $C^{2}$ estimate for convex solutions to \eqref{Orlicz} as below.
\begin{lemma}\label{c2}
Let $\theta\in(0,\frac{\pi}{2})$. Suppose $h$ be a positive, smooth, and strictly convex solution to \eqref{Orlicz}. Denote $\hat{f}=(f(\xi,h))^{\frac{1}{n}}$. If
\begin{align*}
\frac{1}{C_{0}}\leq h\leq C_{0},\ |\nabla h|\leq C_{0},\ \hat{f}_{h}\geq -1+\delta,\quad \rm{for\ some}\ \delta>0,
\end{align*}
for some constant $C_{0}$, then, $\sigma_{1}(\lambda)\leq C$ for some constant depending only on {$n$, $\theta$, $C_{0}$, $\delta$, and $f$}.
\end{lemma}
\begin{proof}
Denote that $F=\sigma_{n}^{\frac{1}{n}}(\lambda)$. If the maximum of $\sigma_{1}$ is attained in the interior of $\CC$, then
\begin{align*}
0\geq F^{ij}\nabla^{2}_{ij}\sigma_{1}&=-g^{mn}F^{ij,pq}b_{ij,m}b_{pq,n}-n\hat{f}+\Delta \hat{f}+F^{ij}g_{ij}\sigma_{1}\\
&\geq -n\hat{f}+F^{ij}g_{ij}\sigma_{1}+\hat{f}_{\xi\xi}+2\hat{f}_{\xi h}\nabla h+\hat{f}_{hh}|\nabla h|^{2}+\hat{f}_{h}\Delta h\\
&\geq  (-1+\delta+\sum_{i}F^{ii})\sigma_{1}-C,
\end{align*}
where we used $g^{mn}F^{ij,pq}b_{ij,m}b_{pq,n}\leq 0$, and one-homogeneity of $F$. The claim follows from $\sum_{i}F^{ii}\geq 1$.

Now we need to treat the case that the maximum of $\sigma_{1}$ is attained at a boundary point, say $\xi_{0}$. {At} $\xi_{0}$, choose an orthonormal {basis} $\{e_{\alpha}\}_{\alpha=1}^{n-1}$ of ${T_{\xi_{0}}\partial}\mathcal{C}_{\theta}$ {that diagonalizes the tangential block of $b_{ij}$, and set} $e_{n}=\mu$. Then we have
\begin{align*}
0\leq F^{\mu\mu}\nabla_{\mu}\sigma_{1}=\cot\theta \sum_{\al}(F^{\mu\mu}-F^{\al\al})(\lambda_{\mu}-\lambda_{\al})+\nabla_{\mu}\hat{f}.
\end{align*}
Hence we obtain
$$\frac{\hat{f}}{n}\sum_{\al}\cot\theta\frac{(\lambda_{\mu}-\lambda_{\al})^{2}}{\lambda_{\mu}\lambda_{\al}}\leq \nabla_{\mu}\hat{f},$$
which implies
$$\sum_{\al}(\frac{\lambda_{\mu}}{\lambda_{\al}}+\frac{\lambda_{\al}}{\lambda_{\mu}}-2)\leq C.$$
Then, we can obtain that
$$\frac{1}{c}\lambda_{\mu}\leq\lambda_{\al}\leq c\lambda_{\mu},$$
for some constant $c$. Since $\det(\nabla^{2}h+hg)=\hat{f}^{n}$, we have $\lambda_{i}\leq C$. Note that the above proof was carried out under the assumption $\nabla_{\mu}\hat{f}>0$. If $\nabla_{\mu}\hat{f}\leq 0$, the proof is trivial.
\end{proof}

	\section{Proof of Theorem \ref{thm1}}\label{sec 4}
We are now ready to prove the noneven case of Theorem \ref{thm1} by applying Theorem \ref{nonhom}.
	\begin{proof}[\textbf{Proof of Theorem \ref{thm1}}]
		
Fix an arbitrarily small $\ep>0$. By Theorem \ref{nonhom}, there exists a convex body $K_{\ep{,\infty}} \in \mathcal{K}^{\circ}_{\theta}$ such that its support function $h_{\ep{,\infty}}$ satisfies, for every Borel set $B\subset \CC$,
		\begin{equation}\label{41}
			\int_{{B}}d\widetilde{S}_{n,\theta}(K_{\ep,\infty})=\int_{{B}}\ell\sigma_{n}(\lambda(K_{\ep,\infty}))d\mathcal{H}^{n}=\int_{{B}}c_{\ep}\ell\psi(\xi)h_{\ep,\infty}^{p-1}\phi_{\ep}(h_{\ep,\infty})d\mathcal{H}^{n},
		\end{equation}
{With the same initial body for all $\ep$, the uniform bound for $R_{\tau}$ in the proof of Lemma~\ref{m1} implies that all the limiting bodies $K_{\ep,\infty}$ lie in a fixed ball.} {Since the normalized flow preserves volume and volume is continuous under Hausdorff convergence, $V(K_{\ep,\infty})=V(\whs_0)>0$ for every $\ep$.} By Blaschke's selection theorem and Lemma \ref{Gausslimit}, there exists a sequence $\ep_{i}\rightarrow 0$ such that $K_{\ep_{i},\infty}$ converges to a $\theta$-capillary convex body $L\in \mathcal{G}_{\theta}$. {Since $0\in K_{\ep_i,\infty}$ for every $i$, Hausdorff convergence gives $0\in L\cap\partial\R^{n+1}_{+}=L_f$.} Hence,
		$$h_{\ep_{i},\infty}\overset{\mathrm{uniformly}}{\longrightarrow} \ h_{L}.$$
{By the uniform bounds in Theorem~\ref{nonhom}, after passing to a further subsequence and retaining the same notation, we have}
		$$c_{\ep_{i}}\rightarrow c_{1}>0.$$
Moreover, since $p>1$ and $h_{\ep_{i},\infty}\leq C$ for all $i=1,2,\ldots$, the functions $h_{\ep_{i},\infty}^{p-1}$ converge uniformly to $h_{L}^{p-1}$. Thus, using $\phi_{\ep_{{i}}}(h_{\ep_{i},\infty})\leq 1$,
		\begin{align*}
			&\left|\int_{{B}}c_{\ep_{i}}\ell\psi(\xi)h_{\ep_{i},\infty}^{p-1}\phi_{\ep_{{i}}}(h_{\ep_{i},\infty})d\mathcal{H}^{n}-\int_{{B}}c_{1}\ell\psi(\xi)h_{L}^{p-1}d\mathcal{H}^{n}\right|\\
			=&\left|\int_{{B}\cap\{h_{\ep_{i},\infty}\mathrel{{<}} 2\ep_{{i}}\}}\ell\Big(c_{\ep_{i}}\psi h_{\ep_{i},\infty}^{p-1}\phi_{\ep_{{i}}}(h_{\ep_{i},\infty})-c_{1}\psi h_{L}^{p-1}\Big)d\mathcal{H}^{n}+\int_{{B}\cap\{h_{\ep_{i},\infty}\geq 2\ep_{{i}}\}}\ell\psi\Big(c_{\ep_{i}}h_{\ep_{i},\infty}^{p-1}-c_{1}h_{L}^{p-1}\Big)d\mathcal{H}^{n}\right|\\
			\leq& \int_{{B}\cap\{h_{\ep_{i},\infty}\mathrel{{<}} 2\ep_{{i}}\}}c_{\ep_{i}}\ell\psi h_{\ep_{i},\infty}^{p-1}\phi_{\ep_{{i}}}(h_{\ep_{i},\infty})d\mathcal{H}^{n}+ \int_{{B}\cap\{h_{\ep_{i},\infty}\mathrel{{<}} 2\ep_{{i}}\}}c_{1}\ell\psi h_{L}^{p-1}d\mathcal{H}^{n}\\
			&+\left|\int_{{B}\cap\{h_{\ep_{i},\infty}\geq 2\ep_{{i}}\}}\psi\ell\Big(c_{\ep_{i}}h_{\ep_{i},\infty}^{p-1}-c_{1}h_{L}^{p-1}\Big)d\mathcal{H}^{n}\right|\\
			\leq&C\Big((2\ep_{i})^{p-1}+(2\ep_{i}+o(1))^{p-1}\Big)+\int_{{B}\cap\{h_{\ep_{i},\infty}\geq 2\ep_{{i}}\}}\Big|\ell\Big(c_{\ep_{i}}\psi h_{\ep_{i},\infty}^{p-1}-c_{1}\psi h_{L}^{p-1}\Big)\Big|d\mathcal{H}^{n}.
		\end{align*}
Passing to the limit $\ep_{i}\rightarrow 0$, we obtain, for any Borel set $B\subset \CC$,
		\begin{equation}\label{42}
			\lim_{i\rightarrow \infty}\int_{{B}}d\widetilde{S}_{n,\theta}(K_{\ep_{i},\infty})=\lim_{i\rightarrow \infty}\int_{{B}}c_{\ep_{i}}\ell{\psi(\xi)} h_{\ep_{i},\infty}^{p-1}\phi_{\ep_{{i}}}(h_{\ep_{i},\infty})d\mathcal{H}^{n}=\int_{{B}}c_{1}\ell\psi h_{L}^{p-1}d\mathcal{H}^{n}.
		\end{equation}
Combining \eqref{42} with Theorem \ref{weakconverge} and Remark \ref{re}, we conclude $L$ satisfies
		$$\int_{{B}}d\widetilde{S}_{n,\theta}(L)=\int_{{B}}c_{1}\ell\psi(\xi)h_{L}^{p-1}d\mathcal{H}^{n}\ \ \mathrm{for} \ \ \mathrm{Borel\ sets}\ B \subset \CC.$$
Then $\tilde{L}=c_{1}^{\frac{1}{p-n-1}}L$ satisfies
$$\int_{{B}}d\widetilde{S}_{n,\theta}(\tilde{L})=\int_{{B}}\ell\psi(\xi)h_{\tilde{L}}^{p-1}d\mathcal{H}^{n}\ \ \mathrm{for} \ \ \mathrm{Borel\ sets}\ B \subset \CC.$$	
The proof of the uniqueness is analogous to the proof in \cite{GX18}.
	
For the even case of Theorem \ref{thm1}, we will give a new proof that differs from that in \cite{M-W-W1}.
Clearly, $\tilde{L}$ is an even capillary convex body whenever $\psi$ is even. By Lemma \ref{lower}, there exists $\varepsilon_0>0$ such that $h_{\varepsilon,\infty}\geq \frac{C}{2}$ for all $\varepsilon\in(0,\varepsilon_0)$. Lemma \ref{m1} and Lemma \ref{lem-c1est} yield uniform upper bounds for $h_{\varepsilon,\infty}$ and $|\nabla h_{\varepsilon,\infty}|$ independent of $\varepsilon$. Then, by Lemma \ref{c2}, together with the Evans--Krylov theory and the Schauder theory, we obtain uniform $C^\infty$ estimates for $h_{\varepsilon,\infty}$ independent of $\varepsilon\le\varepsilon_0$. Hence there is a subsequence $\{\varepsilon_j\}_{j\ge1}$ with $\varepsilon_j\to0^+$ such that $h_{\varepsilon_j,\infty}\to h_{L}$ uniformly on $\CC$ as $j\to\infty$. Therefore $\tilde{L}$ is an even capillary convex body. This completes the proof of Theorem \ref{thm1}.	
\end{proof}

\vskip 2mm {\bf Acknowledgments}.
The research of GL was supported by NSFC (12261105).
\section*{Conflict of Interest Statement}
The authors declare that they have no conflict of interest.

\section*{Data Availability Statement}
No datasets were generated or analyzed during the current study.

	\bigbreak
	
\noindent Shanwei Ding,  {\tt dingsw@hust.edu.cn} \\
School of Mathematics and Statistics, Huazhong University of Science and
Technology, Wuhan, Hubei, 430074, China\\

	\noindent  Guanghan Li, {\tt ghli@whu.edu.cn} \\
	School of Mathematics and Statistics, Wuhan University,
	Wuhan, Hubei, 430072, China\\

	\noindent  Mengliang Liu,  {\tt  liumengliang@whu.edu.cn}\\
	School of Mathematics and Statistics, Wuhan University,
Wuhan, Hubei, 430072, China\\
	
\end{document}